\documentclass[11pt]{amsart}
\usepackage[margin=1in]{geometry}
\usepackage{amsmath,amssymb,amsthm}
\usepackage{enumitem}
\usepackage{hyperref}
\usepackage{tikz}
\usepackage{graphicx}
\DeclareMathAlphabet{\mathscr}{OT1}{pzc}{m}{it}

\usepackage{float}

\usepackage{datetime2}

\usepackage{mathtools}

\newcommand{\K}{\mathbb{K}}
\newcommand{\G}{\mathsf{F}}
\newcommand{\GG}{\mathsf{G}}
\newcommand{\bp}{\mathscr{o}}
\newcommand{\KG}{\K[\G]}
\newcommand{\KGG}{\K[\GG]}
\newcommand{\Sp}{\mathsf{Sp}}
\newcommand{\ESp}{\mathsf{ESp}}

\newcommand{\GL}{\mathsf{GL}}

\newcommand{\SL}{\mathsf{SL}}

\newcommand{\Nom}{\mathsf{I}(\omega)}
\newcommand{\dd}{\mathrm{dist}^\dagger}
\newcommand{\ddl}{\mathrm{dist}^\dagger_\ell}
\newcommand{\EE}{\mathcal{E}}
\newcommand{\EEl}{\mathcal{E}_{\ell}}

\newcommand{\diam}{\mathrm{diam}}

\newcommand{\M}{\mathsf{M}}
\newcommand{\N}{\mathbb{N}}

\newcommand{\T}{{}^{\mathsf T}}

\newcommand{\Z}{\mathbb{Z}}

\newcommand{\oo}{\omega}

\newcommand{\supp}{\mathsf{supp}}

\newtheorem{theorem}{Theorem}[section]
\newtheorem{proposition}[theorem]{Proposition}
\newtheorem{lemma}[theorem]{Lemma}
\newtheorem{corollary}[theorem]{Corollary}
\theoremstyle{definition}
\newtheorem{definition}[theorem]{Definition}

\newtheorem*{mainthmA}{Theorem A}
\newtheorem*{mainthmB}{Theorem B}

\title{Generators of $\Sp(2,\KG)$ for $\G$ a free group}
\author{Adem Zeghib}
\date{\today}

\begin{document}

\begin{abstract}
    Let $\K$ be a field of characteristic different than $2$ and $\G$ be a finitely generated free group. The group ring $\KG$ is naturally equipped with an involutive anti homomorphism extending $g \mapsto g^{-1}$ which allow us to define the symplectic group $\Sp(2,\KG)$, in a non commutative context. We exhibit a generating set for $\Sp(2,\KG)$ by reducing the \textit{antidistance} of an isotropic vectors using the Cayley tree of $\G$. Our argument is an elaboration on the unique product property and inspired from the work of Hog-Angeloni on $\GL(n,\KG)$. We also prove that, despite being elementary generated, $\Sp(2,\KG)$ is not finitely generated for $\K$ finite.
\end{abstract}

\maketitle
\section{Introduction}

Let $\K$ be a field and $\GG$ a group. The group ring $\KGG$ consists of the formal sums $\sum \lambda_g g $ with $\lambda_g \in \K$ and $g \in \GG$ that have finite support. Groups rings create natural bridges between algebra and group theory; properties of $\GG$ can be deduced using ring theoretic properties of $\KGG$ and conversely. This approach goes back at least to Magnus \cite{magnus1935beziehungen}, who embedded free groups in rings of non commutative power series to study their lower central series. 

For a torsion free group $\GG$, Kaplansky \cite{Kaplansky1957} raised a series of questions well known as the Kaplansky conjectures: $\KGG$ has only two idempotents $0$ and $1$, it should have no zero divisors and its unit should be trivial, i.e. $\KGG^{\times} = \K^* \times \GG$. The unit conjecture had already been considered by Higman \cite{higman1940units}. The zero divisor conjecture is known for a large class of groups, notably for elementary amenable groups. The unit conjecture, in contrast is false: Gardam \cite{gardam2021counterexample} gave a non trivial unit in $\mathbb{F}_2[\text{P}]$ where $\text{P}$ is the Promislow group \cite{promislow1988simple}. Murray then extended the result to every postive characteristic field and Gardam later extended his result to the field $\mathbb{C}$.

The unique product property (UPP) is an ad hoc notion introduced to study theses conjectures: we say that $\GG$ has UPP if for all non empty finite subsets $A,B \subset \GG$ there exists at least one element  $ab \in AB$ such that if $ab=a'b'$ with $(a',b') \in A\times B$ then $a=a'$ and $b=b'$.
If a group has UPP, then it verifies the zero and unit conjectures. Free groups and more generally left orderable groups have UPP. In \cite{Delzant1997}, Delzant showed that a residually finite hyperbolic group has virtual UPP. We prove in a companion paper \cite{zeghib2026ringhyperbolic} that the latter result can be extended to relatively hyperbolic group with left orderable parabolic groups. Bowditch \cite{bowditch2000variation} introduced a variation of UPP called diffuse group, which forces units of $\KGG$ to be trivial, see \cite{KionkeRaimbault2016} for examples. Note that torsion free groups without UPP do exist and it is exactly where Gardam's unit conterexample lies \cite{gardam2023non}.  \newline

A closely related question is to describe, for a ring $\text{R}$, a generating set for the automorphims group $\GL(n,\text{R})$ of the $\text{R}$-module $\text{R}^n$. We define in this way, as the automorphims group $\GL(n,\KGG)$ of the right $\KGG$ module $\KGG^n$ (for more details see  \cite{cohn2006free}, chapter 0). A first theorem toward this direction is due by Cohn \cite{cohn1964free} where he proved that ideals of free rings are free. In \cite{cohn1966structure}, he then proved that $\GL(2,\KG)$ is generated by elementary matrices for $\G$ a free group. Hog-Angeloni \cite{hog2006short} gave a topological proof of Cohn's theorem using the geometry of the Cayley Tree of the free group, a natural corollary is that $\GL(n,\KG)$ is finitely generated if $\K$ is finite. Recently, Avramidi and Delzant \cite{avramidi2023group} proved a similar statement for $\G$ a finitely generated hyperbolic group with large displacement on a hyperbolic space. From these results, they derive striking topological consequences such as in \cite{wall1965finiteness} Proposition 3.3 and Theorem 7 in \cite{avramidi2023group}.

A construction generalizing symplectic groups to a non commutative setting was studied in \cite{alessandrini2022symplectic}. The authors introduced the symplectic group $\Sp_2(A,\sigma)$ with $A$ an algebra equipped with $\sigma$ and involutive antimorphism. The group ring $\KGG$ carried a natural involutive antimorphism $\overline{\cdot}$ sending a group element to its inverse and extending it linearly. Using this involution, one can define in the same fashion as in \cite{alessandrini2022symplectic} a symplectic group 

$$\Sp(2n,\KGG): = \{ M \in \GL(2n,\KGG): \T\overline{M} J M = J \} $$

where $J \in \GL(2n,\Z)$ is the "standard" antisymmetric matrix. If $\GG$ is trivial, then it recovers the usual symplectic group $\Sp(2n,\K)$. \newline

Our goal is to describe a generating set for the group $\Sp(2,\KG)$ when $\G$ is a finitely generated free group. Our strategy follows from the classical argument used for the group $\Sp(2n,\Z)$: we explain how one can reduce an isotropic \emph{unimodular} vector by applying elementary symplectic transvections and symplectic diagonal matrices. Our approach is inspired by the proof of Hog-Angeloni \cite{hog2006short}. She proved that given an unimodular vector, one can reduced it by elementary transvections to a vector of the form $\begin{pmatrix} \alpha &0 & 0 & \cdots & 0\end{pmatrix}$ using the geometry of the Cayley tree of a free group. She concludes by saying that at each step, the elementary transformation decreases the sum of the diameters of each component. In our study, we introduce the notion of \emph{antidiameter} between the support of two elements in $\KG$. This is the complexity that we aim to reduce at each step.\newline
 We define $\ESp(2,\KG):= \langle\begin{pmatrix}
    1 & \tau \\
    0 & 1
\end{pmatrix}, \begin{pmatrix}
    1 & 0 \\
    \tau & 1
\end{pmatrix}  \text{ with } \overline{\tau} = \tau\rangle$ and  $D_{2}: =\langle diag(\alpha, \overline{\alpha}^{-1}) \rangle_{\alpha \in \KG^{\times}}$. We obtain :

\begin{mainthmA}

    Let $\G$ be a finitely generated free group and $\K$ a field of characteristic different than 2. The group $\Sp(2,\KG)$ is generated by 

         $$\langle \ESp(2,\KG) \text{, }  D_{2} \rangle$$
            
\end{mainthmA}

A natural follow up question is whether $\Sp(2,\KG)$ is finitely generated when $\K$ is finite.  After showing that $\GL(n,\KG)$ is elementary generated, Avramidi and Delzant \cite{avramidi2023group} show that if $\K$ is finite, then $\GL(n,\KG)$ is finitely generated. The mechanisms they use do not apply to $\Sp(2,\KG)$. Indeed, we get the following : 

\begin{mainthmB}
    For $\G$ a free group and $\K$ a finite field of characteristic different than 2, the group $\Sp(2,\KG)$ is not finitely generated.
\end{mainthmB}

This is Theorem \ref{theorem:B}. 

 In subsequent work, we will study the more general case of $\Sp(2n,\KG)$. \newline

\textbf{Organization of the proof}: Section 2 recalls basic facts about group rings and Cayley graph of a free group. Section 3 introduces the group $\Sp(2,\KG)$, works out the structure of elementary transformations and we prove Theorem B. Section 4 contains the heart of the machinery: we define the antidistance and study how one can reduce a certain complexity whenever we have an isotropic vector. This leads to Theorem A. 

\textbf{Acknowledgement :} I am deeply grateful to my PhD advisor François Dahmani, for his guidance, stimulating conversations, constant support, and careful reading of earlier drafts. The author is supported by ANR GOFR  (ANR-22-CE40-0004). \newline

\textbf{AI declaration :} No generative AI tool has been used in any stage of this work. All the mathematical arguments have been developed without the use of AI, and the manuscript has been entirely human-written.

\section{Generalities} \label{section:generalities}

\subsection{Group Ring}

\begin{itemize}

    \item Let $\K$ a field and $\GG$ a group. The group ring of $\GG$ over $\K$ is 
    $$\KGG: = \{ \sum_{g\in \GG} \lambda_gg : \lambda_g \in \K, \lambda_g =0 \text{ for all but finitely many } g \in \GG\} $$
    \item Let $\zeta: =\sum \lambda_i g_i $, with $\lambda_i \in \K$ and $g_i \in \G$. We define the support of the group ring element $\zeta$ such as 
     $$ \supp(\zeta): = \{ a_i \in \G \text{ such that }  \lambda_i \ne 0\}.$$

     \item Inner product: let $u := \begin{pmatrix}\zeta_1  & \zeta_2 & \cdots &\zeta_n \end{pmatrix} \in \KG^n$ and $v:=\begin{pmatrix} \xi_1 & \xi_2 & \cdots & \xi_n \end{pmatrix} \in \KG^n$, we define the inner product as usual : 

        $$ u \cdot v := \sum_{i=1}^n \zeta_i\xi_i  $$

    \item We define the set of unimodular vectors by :

    $$ \KG^{n,\times} : = \left\{ u \in \KG^n \Big| \exists v \in \KG^n \text{ such that }  v\cdot u =1\right\} $$

    \item Let $n \in \N^*$, we define the set of $n \times n$ matrices with entries in $\KG$ by : 

    $$\M_n(\KG): = \left\{ (\zeta_{ij})_{1\le i,j \le n} \text{ where } \zeta_{ij} \in \KG \right\}.$$

    \item We define the group of linear matrices as follows : 

    $$ \sf{Aut}_{\KG}(\KG^n))= \left\{ A \in \M_n(\KG) \Big|  \exists B \in M_n(\KG), B \times A = A\times B = I_n\right\} $$

    \item Involutive antimorphism: we define 

        \[
\begin{array}{rcl}
\overline{\,\cdot\,} : \KG & \longrightarrow & \KG \\[2pt]
\displaystyle\sum_{g \in \G} \lambda_g\, g & \longmapsto & \displaystyle\sum_{g \in \G} \lambda_g\, g^{-1}
\end{array}
\]

        \begin{itemize}
            \item For all $\zeta, \xi \in \KG$, we have that $\overline{\zeta \times\xi}= \overline{\xi} \times \overline{\zeta}$
            \item For all $\zeta \in \KG$, $\overline{\overline{\zeta}} = \zeta$
        \end{itemize}
    
\end{itemize}
\subsection{Cayley tree of a finitely generated free group}

Recall that if $\G$ is a free group, the choice of a basis give a Cayley graph that is a tree. The word metric is a distance between vertices. For $\zeta \in \KG$, we define $\diam(\zeta): = \diam (\supp(\zeta))$ with the convention that  $\diam(\zeta): = -\infty$ if $\zeta = 0$. \newline

Recall the following idea which is the seed idea of \cite{Delzant1997}.

\begin{proposition}\label{prop:extremalupp} [Extremal unique product property ]
If $\G$ is a free group, $\G$ has the unique product property. More precisely, the element of maximal length in a product of two finite sets is obtained just once.
\end{proposition}

See \cite{zeghib2026ringhyperbolic} for a discussion on the free product and relatively hyperbolic groups.

\section{On the group \texorpdfstring{$\Sp(2,\KG)$}{Sp(2n,KG)} }

\subsection{Definition}

Let $J : = \begin{pmatrix} 0 & -1 \\ 1 & 0 \end{pmatrix}$. We define 

$$ \Sp(2,\KG):= \left\{ M \in \GL(2,\KG) \text{ : }  \T\overline{M} J M = J \right\}. $$

We defined the form $\omega$ as follow : 

$$ \omega : \KG^{2} \times \KG^{2} \longrightarrow \KG, (u,v) \longmapsto {}^{\mathsf T}\overline{u}Jv $$

\begin{proposition} [\cite{alessandrini2022symplectic}]
    $\Sp(2,\KG)$ is a subgroup of $\GL(2,\KG)$.
\end{proposition}

\subsection{Triangular and diagonal matrices}

In this part, we give a description of triangular and diagonal matrices that belong to the group $\Sp(2,\KG)$. We suppose that $\KG$ has trivial units, i.e. $\KG^{\times} = \K^* \times \G$.

\begin{proposition}\label{proposition:triangular}
    Let $A \in \Sp(2,\KG)$. If $A$ is an upper triangular matrice, then there exists $\alpha \in \KG^{\times}$ and $ \tau \in \KG$ such that $\alpha \overline{\tau} = \tau \overline{\alpha}$ such that 

    $$ A = \begin{pmatrix}
        \alpha & \tau \\ 0 & \overline{\alpha}^{-1}
    \end{pmatrix}.$$

In particular if $A \in \Sp(2,\KG)$ is diagonal and $\KG$ has trivial units, then there exists $\lambda \in \K^*$ and $g \in \G$ such that  

$$ A = \begin{pmatrix}
        \lambda g & 0 \\ 0 & \lambda^{-1}g
    \end{pmatrix} .$$
    
\end{proposition}

\begin{proof}
    Let $A \in \Sp(2,\KG)$ be a triangular matrix. Then, there exists $\alpha, \beta \in \KG^{\times}$ such that $$ A = \begin{pmatrix}
        \alpha & \tau \\ 0 & \beta
    \end{pmatrix} $$
    We have 

    $$^T\overline{A}JA=\begin{pmatrix}
\overline{\alpha} & 0 \\
\overline{\tau} & \overline{\beta}  
\end{pmatrix}
\begin{pmatrix}
0 & 1 \\
-1 & 0  
\end{pmatrix}  
\begin{pmatrix}
\alpha & \tau \\
0 & \beta  
\end{pmatrix}= 
\begin{pmatrix}
0 & \overline{\alpha} \\
-\overline{\beta} & \overline{\tau}
\end{pmatrix} \begin{pmatrix}
\alpha & \tau \\
0 & \beta  
\end{pmatrix}=  \begin{pmatrix}
0 & \overline{\alpha}\beta \\
-\overline{\beta}\alpha & \overline{\tau}\beta-\overline{\beta}\tau  
\end{pmatrix} $$

Since $A \in \Sp(2,\KG)$, it leads to the following equations 

 $$
\left\{
    \begin{array}{ll}
        \overline{\alpha}\beta= 1 & \\
        -\overline{\beta}\alpha= -1 & \\
         \overline{\tau}\beta-\overline{\beta}\tau =0 & \\
    \end{array}
   \right.
    $$
The first and second equations are equivalent and we get that $\beta = \overline{\alpha}^{-1}$ and $\alpha \overline{\tau}= \overline{\alpha} \tau$.
Therefore 

$$ A = \begin{pmatrix}
        \alpha & \tau \\ 0 & \overline{\alpha}^{-1}
    \end{pmatrix} \text{ with } \overline{\alpha} \tau = \overline{\tau} \alpha$$

\end{proof}

\subsection{The isotropic cone}

Recall that

 $$ \omega : \KG^{2} \times \KG^{2} \longrightarrow \KG, (u,v) \longmapsto {}^{\mathsf T}\overline{u}Jv $$

Let $u  =\begin{pmatrix} \zeta & \xi \end{pmatrix}$, we have that 

$$\oo (u,u ) = \overline{\zeta} \xi - \overline{\xi} \zeta$$

\begin{definition}[Antidistance]

Let $X,Y$ be two finite subsets of $\G$. We define the antidistance between $X$ and $Y$ by 

 $$ \dd(X,Y): = \text{max} \{ d(a\bp,b \bp): a\in X, b\in Y\} \in \{-\infty \}\cup [0,+\infty[ $$

with the convention $\dd(X,Y) = - \infty $ if $X = \emptyset$ or $Y = \emptyset$.
We denote by 

$$ \EE(X,Y): = \{ (a,b) \in X \times Y : d(a \bp, b \bp) = \dd(X,Y) \} $$

the set of couples realizing the antidistances.
    
\end{definition}

For $\zeta, \xi \in \KG$, we set 

$$\dd(\zeta, \xi): = \dd (\supp(\zeta),\supp(\xi)) \text{ and } \EE(\zeta,\xi):=\EE (\supp(\zeta),\supp(\xi))$$

If $\zeta=0$ or $\xi= 0$, then we put $\dd(\zeta, \xi) = -\infty$.

We say that a vector $u = ( \zeta, \xi) \in \KG^2$ is isotropic if 

$$  \oo (u ,u) = 0 $$

\begin{lemma}\label{lemma:iso}
    Let $u \in \KG^{2}$ be an isotropic vector. Then for all $A \in \Sp(2,\KG)$, $Au$ is also isotropic.
\end{lemma}

We denote by $\Nom$ the isotropic cone.

\subsection{The group \texorpdfstring{$\Sp(2,\KG)$}{Sp(2n,KG)} for \texorpdfstring{$\G$}{G} a free group is not finitely generated}

To conclude this part, we prove that $\Sp(2,\KG)$ for $\G$ a free group is not finitely generated. Let us first recall Nagao's theorem : 

\begin{theorem}\cite{nagao1959gl2}
    Let $\K$ be a field, then $\GL(2,\K[X])$ is not finitely generated.
\end{theorem}

In $\Sp(2,\KG)$ as in $\GL(2,\K[X])$, there are too few diagonal matrices to obtain all elementary matrices from finitely many of them. That is why the two groups exhibit the same behavior. 

\begin{theorem}\label{theorem:B}
   For $\G$ a finitely generated free group and $\K$ a finite field,  the group $\Sp(2,\KG)$ is not finitely generated.
\end{theorem}

\begin{proof}
Let $\G$ be  a free group and $x_1,x_2,...,x_r$ be a basis. Consider the following surjective homomorphim of group 
$$\phi : \G \longrightarrow \Z, \quad \prod_{i=1}^m x_{i_j}^{k_{i,j}} \longmapsto  t^{\sum_{j=1}^mk_{i,j}} $$

We extend it $\K$ linearly to get a ring homomorphism $\phi : \KG \longrightarrow \K[\Z]$ without changing its notation. 

This gives us the following group homomorphism 

$$\Sp(2,\KG) \longrightarrow \Sp(2,\K[\Z]) \quad A= (a_{ij}) \longmapsto \phi(A): = (\phi(a_{ij})) $$

Now, since it is surjective, if $\Sp(2,\KG)$ is finitely generated then $\Sp(2,\K[\Z])$ also if finitely generated. 

Therefore, it suffices to prove that $\Sp(2, \K[\Z])$ is not finitely generated.

Take $A \in \Sp(2,\K[\Z])$, by Theorem A we have that there exists $k\in \Z$ such that $B:=\begin{pmatrix}
    t^k & 0 \\
    0 & t^k
\end{pmatrix}A \in \Sp(2, \K[\Z]) \cap \SL(2,\K[\Z])$ therefore $B$ verifies the two equations 

 $$
\left\{
    \begin{array}{ll}
        ^TBJB=J  \\
          ^T\overline{B}JB= J\\
    \end{array}
   \right.
    $$
which leads to $^T(B-\overline{B})JB = 0 $ and since $J$ and $B$ are invertible, we get that $\overline{B} = B$, i.e. the coefficients of $B$ belong to the ring $\K[t+t^{-1}]$. 

Let us show that $\K[t+t^{-1}]$ is isomorphic to $\K[x]$.

Indeed, set for all $n \in \N^*$
        \[
\begin{array}{rcl}
 \psi_n:  \K_n[x] & \longrightarrow & \K_n[x+x^{-1}] \\[2pt]
\displaystyle P(x) & \longmapsto & P(x+x^{-1})
\end{array}
\]

 $\psi_n$ is an endomorphism and its kernel is trivial. Therefore, it is an isomorphism. Also, we have that $\psi_n(PQ)= P(x+x^{-1})Q(x+x^{-1})= \psi_n(P) \psi_n(Q)$.

 This leads to the fact that $\Sp(2n,\K[\Z]) \cap \SL(\K[\Z]) = \SL(2,\K[x+x^{-1}]) $.

By Nagao's theorem \cite{nagao1959gl2}, we get that $\SL(2,\K[x])$ is not finitely generated since it is of finite index in $\GL(2,\K[x])$ because $\K$ is finite. Therefore, $\Sp(2,\K[\Z]) \cap \SL(2,\K[\Z])= \SL(2,\K[t+t^{-1}])$ is also not finitely generated. Moreover, since 

$$\Sp(2,\K[\Z]) = \Z \times \SL(2,\K[t+t^{-1}]) \text{ with } \Z= <\begin{pmatrix}
    t & 0 \\ 0 & t
\end{pmatrix} > \text{ central in } \Sp(2,\K[\Z])$$

we conclude that $\Sp(2,\K[\Z])$ is also not finitely generated. More precisely, we get that $\ESp(2,\KG)$ is not finitely generated.

\end{proof}

\section{Study of the isotropic cone of the form \texorpdfstring{$\oo$}{oo} in dimension 2}

In this part, we fix $\zeta,\xi \in \KG$ both different from $0$. To lighten the notations, we put $\EE:=\EE(\zeta,\xi)$ and $d^{\dagger}:= d(a\bp,b\bp)$ for $(a,b) \in \EE$.

\subsection{Intrinsic metric study}

Road map : The next four lemmas gradually build up the geometric constraints satisfied by elements of $\EE$. Lemma \ref{lemma:nonempty} shows that antidiameters must intersect, and Lemma \ref{lemma:midpoints} determines where. We then look at the projection onto the non empty intersection and distinguish two cases:

\begin{itemize}
    \item if $p(a_0 \bp)=p(a_1\bp)$ and $p(b_0 \bp)= p(b_1 \bp)$ then if $a_0^{-1} b_0= b_1^{-1}a_1$ then partial UPP holds, that is $(a_0,b_0) = (b_1,a_1)$.
    \item if $p(a_0 \bp)=p(b_1 \bp)$ and $p(b_0 \bp)= p(a_1 \bp)$ then $mid[a_0\bp, a_1\bp] = mid[b_0\bp , b_1\bp]$. It follows that this point is the common center of the support of $\zeta$ and $\xi$. 
\end{itemize}

\begin{lemma}\label{lemma:nonempty}
    Let $(a_0,b_0), (a_1,b_1) \in \EE \times \EE $. Then $[a_0\bp,b_0\bp] \cap [a_1\bp,b_1\bp] \ne \emptyset$.
\end{lemma}

    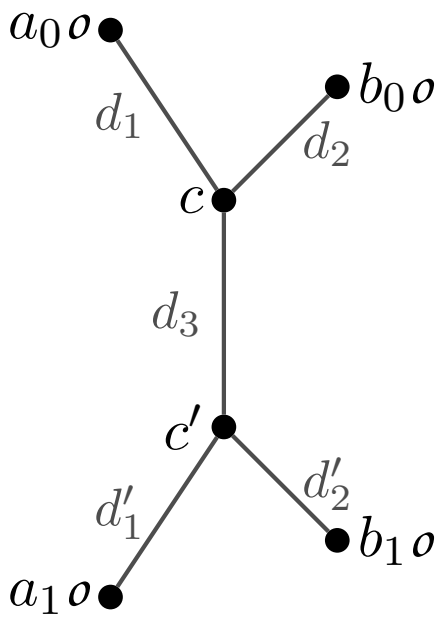
\begin{figure}[H] \phantomsection\label{3}
\centering
\begin{tikzpicture}[scale=0.75]

\tikzset{
        sommet/.style={circle, draw=black, fill=black, inner sep=1.5pt},
        etiquette/.style={font=\small},
        arete/.style={thick, color=black!70}
    }

\node[fill=black, draw, circle, inner sep=1.5pt] (A) at (0,1) {};
\node[circle, draw, fill=black, inner sep=1.5pt] (B) at (0,-1) {};

\node [fill=black, draw, circle, inner sep=1.5pt] (x) at (-1,2.5) {};
\node [fill=black, draw, circle, inner sep=1.5pt] (y) at (1, 2) {};

\node [fill=black, draw, circle, inner sep=1.5pt] (z) at (-1, -2.5) {};
\node [fill=black, draw, circle, inner sep=1.5pt] (w) at (1,-2) {};

\draw[arete] (A) -- node[midway, left, etiquette] {$d_3$} (B);
\draw [arete] (A) -- node[midway, left, etiquette] {$d_1$} (x);
\draw[arete] (A) -- node[midway, right, etiquette] {$d_2$} (y);
\draw[arete] (B) -- node[midway, left, etiquette] {$d_1'$} (z);
\draw[arete] (B) -- node[midway, right, etiquette] {$d_2'$} (w);

\node[left]  at (A) {$c$};
\node[left]  at (B) {$c'$};
\node[left]  at (x) {$a_0\mathscr{o}$};
\node[right] at (y) {$b_0\mathscr{o}$};
\node[left]  at (z) {$a_1\mathscr{o}$};
\node[right] at (w) {$b_1\mathscr{o}$};

\end{tikzpicture}

\caption{Case where $[a_0\mathscr{o}, b_0\mathscr{o}] \cap [a_1 \mathscr{o},b_1 \mathscr{o}] = \emptyset$.}
\end{figure}

\begin{proof}
    Suppose that $[a_0 \bp,b_0\bp] \cap [a_1\bp,b_1\bp] \ne \emptyset$ then we look at the paths $[a_0\bp,b_1\bp]$ and $[a_1\bp,b_0\bp]$ and we have that 

    $$d(a_0\bp,b_1\bp)+ d(a_1\bp,b_0\bp) = (d_1 +d_3 +d'_2) + (d'_1+d_3+d_2)= 2(d^{\dagger} + d_3 ) > d^{\dagger}$$
    From this, we get that one of the geodesic has a length bigger than $d^{\dagger}$ which is absurd.
\end{proof}

We denote by $[c_0,c_1]: = [a_0\bp,b_0\bp] \cap [a_1\bp,b_1\bp]$ and $p$ the projection on the intersection.

\begin{lemma}\label{lemma:midpoints}
    Let $(a_0,b_0), (a_1,b_1) \in \EE \times \EE$ such that $p(a_0\bp) = p(b_1\bp)$ and $p(a_1\bp) = p(b_0\bp)$. Then $ mid [a_0\bp,a_1\bp] \in [c_0,c_1]$ and $mid[b_0\bp,b_1\bp] \in [c_0,c_1]$.
\end{lemma}

\begin{proof}
    Let $m_1: = mid[a_0\bp,a_1\bp]$ and $m_2:= mid[b_0\bp,b_1\bp]$. Suppose, without loss of generality that $m_2 \in [c_0,c_1]$. 

    \textbf{Case 1}: $p(m_1) \ne p(m_2)$ and $m_1 \notin [c_0,c_1]$. \\

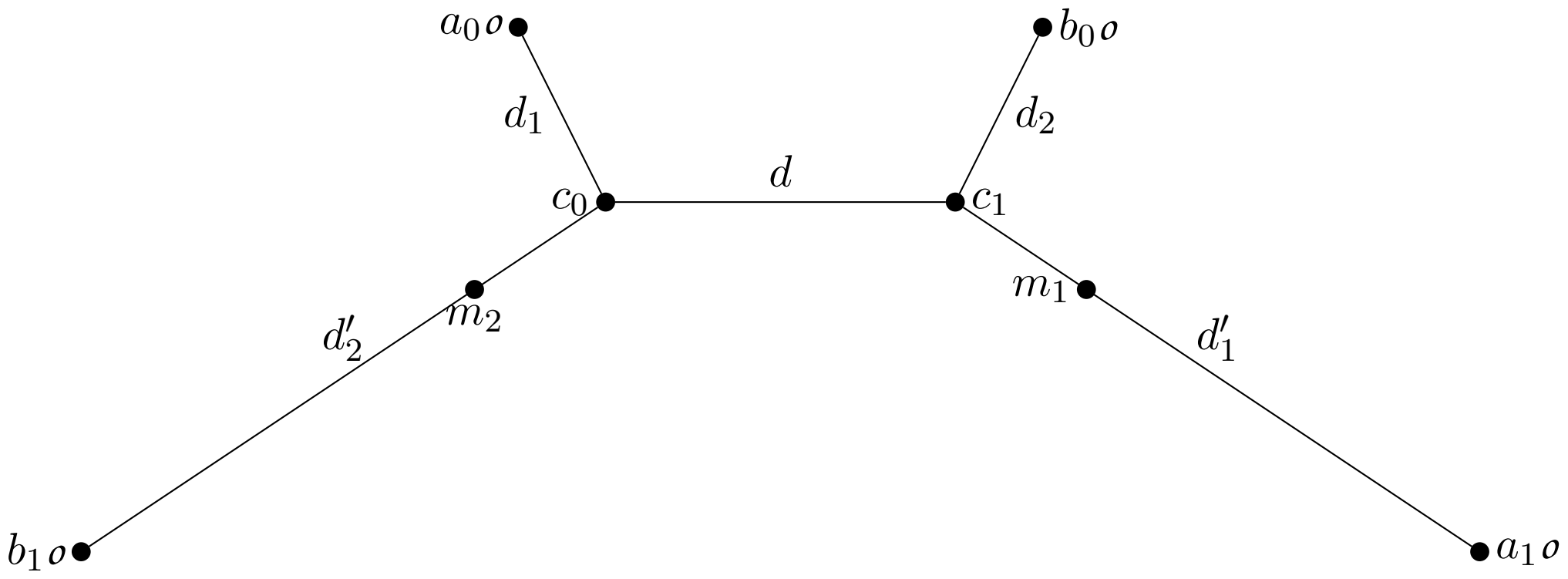
\begin{figure}[H]
\centering
\begin{tikzpicture}[scale=1.5]

\node[circle, draw, fill=black, inner sep=1.5pt] (A) at (-1,0) {};
\node[circle, draw, fill=black, inner sep=1.5pt] (B) at (1,0) {};

\node[circle, draw, fill=black, inner sep=1.5pt] (x) at (-4,-2) {};
\node[circle, draw, fill=black, inner sep=1.5pt] (y) at (-1.5, 1) {};

\node[circle, draw, fill=black, inner sep=1.5pt] (z) at (1.5, 1) {};
\node[circle, draw, fill=black, inner sep=1.5pt] (w) at (4,-2) {};

\node[circle, draw, fill=black, inner sep=1.5pt] (m1) at (1.75, -0.5) {};
\node[circle, draw, fill=black, inner sep=1.5pt] (m2) at (-1.75,-0.5) {};

\draw  (A) -- node[midway, above] {$d$} (B);
\draw  (A) -- node[midway, above] {$d_2'$} (x);
\draw (A) -- node[midway, left] {$d_1$} (y);
\draw (B) -- node[midway, right] {$d_2$} (z);
\draw (B) -- node[midway, above] {$d'_1$}(w);

\node[left]  at (A) {$c_0$};
\node[right]  at (B) {$c_1$};
\node[left]  at (x) {$b_1\mathscr{o}$};
\node[left] at (y) {$a_0\mathscr{o}$};
\node[right]  at (z) {$b_0\mathscr{o}$};
\node[right] at (w) {$a_1\mathscr{o}$}; 

\node[left]  at (m1) {$m_1$};
\node[below] at (m2) {$m_2$}; 

\end{tikzpicture}
\caption{Case where $p(m_1) \ne p(m_2)$ and $m_2 \notin [c_0,c_1]$.}
\end{figure}

    Without loss of generality, we suppose that $p(m_1)= c_1$ and $p(m_2) = c_0$. 
    Since $m_2 \in [b_1\bp,c_0[$ and $m_1 \in ]c_1,a_1\bp]$ we get that $d'_2: = d(b_1\bp,c_0) >d_2 $ and $d'_1:= d(a_1\bp, c_0) > d_1$. Therefore : 
    
        $$ d(b_1\bp,a_1\bp) = d'_2 + d + d'_1 > d_2+d+d_1 = d^{\dagger}$$
    
    \textbf{Case 2}: $p(m_1) = p(m_2)$ and $m_1 \notin [c_0,c_1]$.\\
    Without loss of generality, we suppose that $p(m_1)=p(m_2) =c_1$. 
    Set 

    $$ d_1 = d(a_0\bp,c_0)\text{, } d:=d(c_0,c_1)\text{, } d_2:= d(m_1,b_0 \bp)\text{, } d_3= d(c_1,m_1)\text{, and} $$

    $$ d'_1 = d(a_1\bp,m_2)\text{, } d'_2:= d(b_1\bp,c_0)\text{, } d'_3= d(c_1,m_2)\text{.}$$

    Since $m_2$ is the midpoint of $[b_0\bp,b_1\bp]$, we have  $d_2:= d_3 +d+d'_2$. So, 

    $$d(b_0\bp,a_1 \bp) = d_2+d_3+d'_3+d'_1= (d_3+d+d'_2)+d_3+d'_3+d'_1= (d'_2+d+d'_3+d'_1)+2d_3 = d(b_1\bp,a_0\bp) + 2d_3 > d^{\dagger}$$

    which is again absurd.

    \textbf{Case 3}: $m_1 \in [c_0,c_1]$.\\

\begin{figure}[H]
\centering
\begin{tikzpicture}[scale=1.5]

\node[circle, draw, fill=black, inner sep=1.5pt] (A) at (-1,0) {};
\node[circle, draw, fill=black, inner sep=1.5pt] (B) at (1,0) {};

\node[circle, draw, fill=black, inner sep=1.5pt] (x) at (-1.5,-1) {};
\node[circle, draw, fill=black, inner sep=1.5pt] (y) at (-1.5, 1) {};

\node[circle, draw, fill=black, inner sep=1.5pt] (z) at (5, 2) {};
\node[circle, draw, fill=black, inner sep=1.5pt] (w) at (1.5,-1) {};

\node[circle, draw, fill=black, inner sep=1.5pt] (m1) at (2, 0.5) {};
\node[circle, draw, fill=black, inner sep=1.5pt] (m2) at (0,0) {};

\draw  (A) --  node[midway, above] {$d$}(B);
\draw  (A) -- node[midway, left] {$d'_2$} (x);
\draw (A) -- node[midway, left] {$d_1$} (y);
\draw (m1) -- node[midway, above] {$d_2$}(z);

\draw  (B) --  node[midway, right] {$d'_1$}(w);

\draw (B) -- node[midway, above] {$d_3$}(m1);

\node[left]  at (A) {$c_0$};
\node[above]  at (B) {$c_1$};
\node[left]  at (x) {$b_1\mathscr{o}$};
\node[left] at (y) {$a_0\mathscr{o}$};
\node[right]  at (z) {$b_0\mathscr{o}$};
\node[right] at (w) {$a_1\mathscr{o}$}; 

\node[above]  at (m1) {$m_2$};
\node[below] at (m2) {$m_1$}; 

\end{tikzpicture}
\caption{Case where $m_1 \in [c_0,c_1]$}
\end{figure}
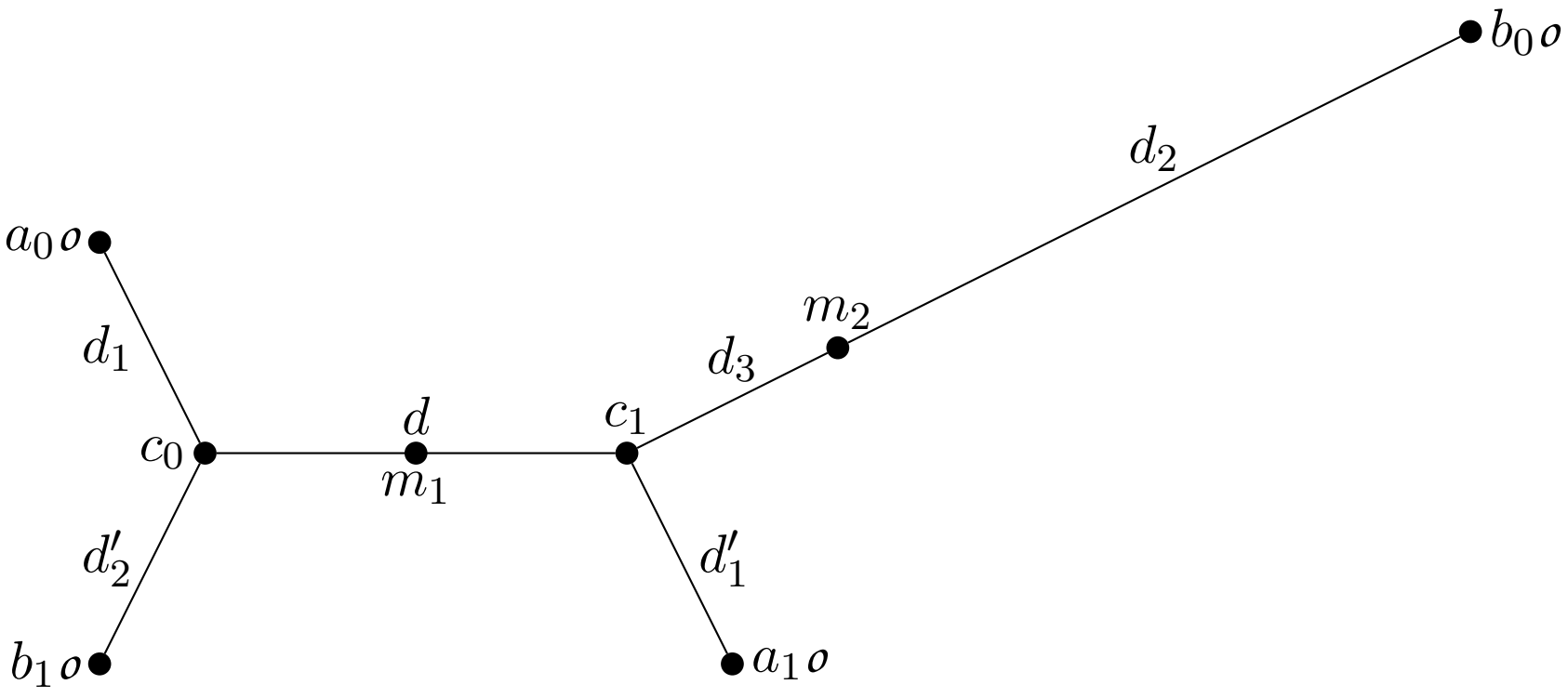

    Since $m_2 \in [c_1,b_0\bp]$ we have $d_2=d_3+d+d'_2$ and $d'_1 < d+d_1$
    Then ,

    $$d(a_0\bp,b_0\bp)= d_1+d+d_3+d_2= d_1+d+d_3+(d_3+d+d'_2)= d'_2+d+(d_1+d)+d_3 $$

    and 

    $$d'_2+d+(d_1+d)+d_3 \ge d'_2 +d+d'_1+2d_3 = d(b_1 \bp,a_1 \bp) +d_3$$

    This leads to 
    $$ d(a_0 \bp, b_0 \bp) \ge d(b_1\bp,a_1\bp) +2d_3 > d(b_1 \bp,a_1 \bp)$$

    In all possible cases, we reach a contradiction, which forces $m_1$ and $m_2$ to belong to the segment $[c_0,c_1]$.
\end{proof}

\begin{lemma} 
    Let $(a_0,b_0 ), (a_1 ,b_1 ) \in \EE \times \EE$ be such that $p(a_0 \bp) = p(b_1 \bp)$. 
    Then $mid[a_0 \bp,a_1 \bp] = mid[b_0 \bp, b_1 \bp]$.
\end{lemma}

\begin{proof}
     Let $m_1: = mid[a_0\bp,a_1\bp]$ and $m_2:= mid[b_0\bp,b_1\bp]$ and suppose that $m_1 \ne m_2$.

 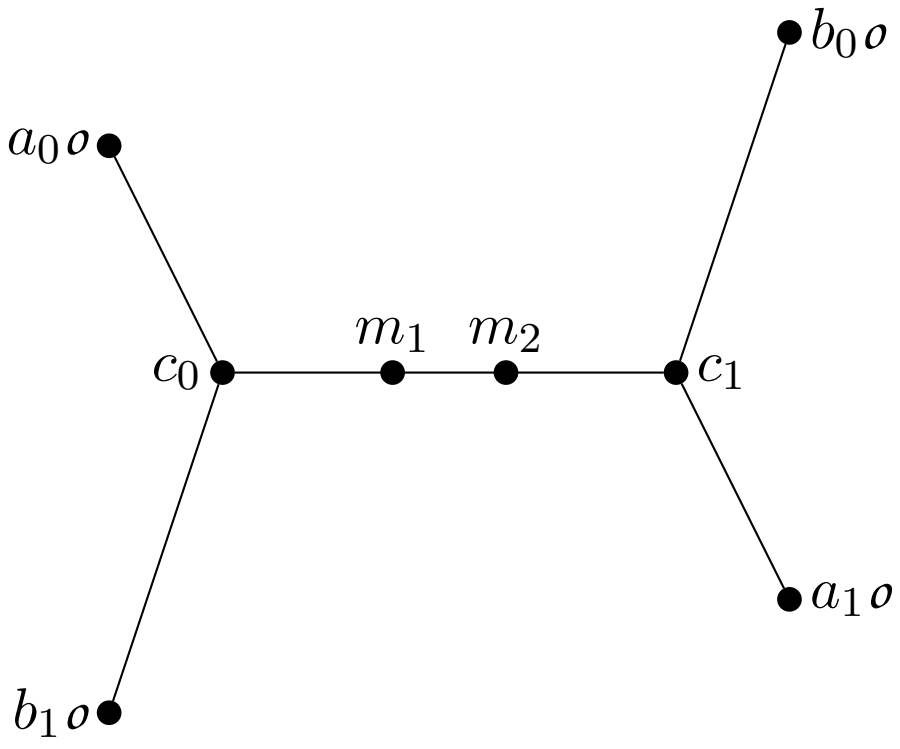
\begin{figure}[H]
\centering
\begin{tikzpicture}[scale=1.5]

\node[circle, draw, fill=black, inner sep=1.5pt] (A) at (-1,0) {};
\node[circle, draw, fill=black, inner sep=1.5pt] (B) at (1,0) {};

\node[circle, draw, fill=black, inner sep=1.5pt] (x) at (-1.5,-1.5) {};
\node[circle, draw, fill=black, inner sep=1.5pt] (y) at (-1.5, 1) {};

\node[circle, draw, fill=black, inner sep=1.5pt] (z) at (1.5, 1.5) {};
\node[circle, draw, fill=black, inner sep=1.5pt] (w) at (1.5,-1) {};

\node[circle, draw, fill=black, inner sep=1.5pt] (m2) at (0.25,0) {};

\node[circle, draw, fill=black, inner sep=1.5pt] (m1) at (-0.25,0) {};

\draw  (A) -- (B);
\draw  (A) -- node[midway, left] {} (x);
\draw (A) -- node[midway, left] {} (y);
\draw (B) -- (z);
\draw (B) -- (w);

\node[left]  at (A) {$c_0$};
\node[right]  at (B) {$c_1$};
\node[left]  at (x) {$b_1\mathscr{o}$};
\node[left] at (y) {$a_0\mathscr{o}$};
\node[right]  at (z) {$b_0\mathscr{o}$};
\node[right] at (w) {$a_1\mathscr{o}$}; 

\node[above] at (m1) {$m_1$};
\node[above] at (m2) {$m_2$};

\end{tikzpicture}
\caption{Case where $p(a_0 \mathscr{o})=p(b_1 \mathscr{o})$ and  $m_1 \ne m_2$}
\end{figure}

     Without loss of generality, we can suppose that $d(a_0\bp, m_2) > d(a_0\bp,m_1)$. 

     We have 
     $$ d(a_0\bp, b_0\bp) = d(a_0\bp,m_1)+d(m_1,m_2)+d(m_2,b_0 \bp) \text{ and } d(a_1\bp,b_1\bp)= d(a_1  \bp, b_1 \bp) = d(a_1\bp, m_1)+ d(m_2,b_0\bp)-d(m_1,m_2)$$

     Since $m_1 \ne m_2$ this leads to $d(a_0 \bp,b_0 \bp) > d(a_1 \bp,b_1 \bp)$.
\end{proof}

We use the notation $m$ the midpoints of $[a_0\bp,a_1\bp]$ and $[b_1 \bp,b_0 \bp]$ when they coincide.

\begin{lemma}[Diameters lemma]\label{lemma:diameters}
    Let $(a_0,b_0), (a_1,b_1) \in \EE \times \EE$. If $p(a_0 \bp) = p(b_1 \bp)$, then $[a_0 \bp,a_1 \bp]$ is a diameter of $\zeta$ and $[b_1 \bp, b_0 \bp]$ is a diameter of $\xi$. 
\end{lemma}

\begin{proof}
    Let $(a_0,b_0 ), (a_1 ,b_1 ) \in \EE \times \EE$ such that $p(a_0 \bp) = p(b_1\bp)$. 
    We denote by $m$ the commun midpoints of $[a_0 \bp,a_1 \bp]$ and $[b_1 \bp,b_0 \bp]$. Let $a' \in \supp(\zeta)$. If $d(a'\bp,m) > d(a_0\bp,m)$ then one of the segment $[a'\bp,b_0 \bp]$ or $[a'\bp,b_1 \bp]$ has a bigger length than $d^{\dagger}$ (according to the projection of $a'$ on the segment $[c_0,c_1]$). Therefore, we must have $d(a',m) \le d(a_0 \bp,m)$. Since $m$ is the midpoint of $[a_0 \bp,a_1 \bp]$, we have that $[a_0 \bp,a_1 \bp]$ actually realizes a diameter of $\supp(\zeta)$. 
\end{proof}

\begin{proposition}[Partial UPP]\label{prop:upp}
Let $(a_0 ,b_0 ), (a_1 ,b_1 ) \in \EE \times \EE$ be such that $a_0^{-1}b_0 = b_1^{-1}a_1$. If $mid[a_0 \bp , b_0 \bp ] = mid [a_1 \bp, b_1 \bp]$, then $(a_0, b_0) = (b_1, a_1)$.    
\end{proposition}

\begin{proof}
    Let $h:=b_1a_0^{-1}$. Since $a_0^{-1}b_0 = b_1^{-1}a_0$; we have that $h$ also equals $a_1b_0^{-1}$. We get that 
    $$ h(a_0 \bp) = b_1 \bp  \quad \text{ and } \quad  h(b_0 \bp) = a_1 \bp$$

    Therefore $h$ send the segment $[a_0 \bp, b_0 \bp]$ onto the segment $[b_1 \bp, a_1 \bp]$. Let $m:= mid[a_0 \bp,b_0 \bp]$, since $h$ is an isometry it sends $m$ onto the midpoint of $[a_1 \bp,b_1 \bp]$. If $mid[a_0\bp,b_0\bp] = mid[a_1\bp,b_1\bp]$, then $h$ fixes $m$ i.e. $h(m)= m$. Since $\G$ acts freely on its Cayley Tree graph we get that $h=e$, which leads to $b_1 = a_0$ and $b_0 = a_1$ 
\end{proof}

\begin{proposition}
    Let $(a_0\bp,b_0\bp), (a_1\bp,b_1 \bp) \in \EE \times \EE$ such that $a_0^{-1}b_0 = b_1^{-1} a_1$. If $p(a_0 \bp) = p(a_1 \bp)$, then $d(a_0 \bp, p(a_0 \bp)) = d(a_1 \bp, p(a_1 \bp))$. Moreover, we have $mid[a_0 \bp, b_0 \bp] = mid[a_1 \bp, b_1 \bp]$.
\end{proposition}

\begin{proof}
    Without loss of generality, we suppose that $p(a_0 \bp) = p(a_1 \bp)= c_0$. If $d(a_1 \bp, c_0) > d(a_0 \bp,c_0)$, then 

    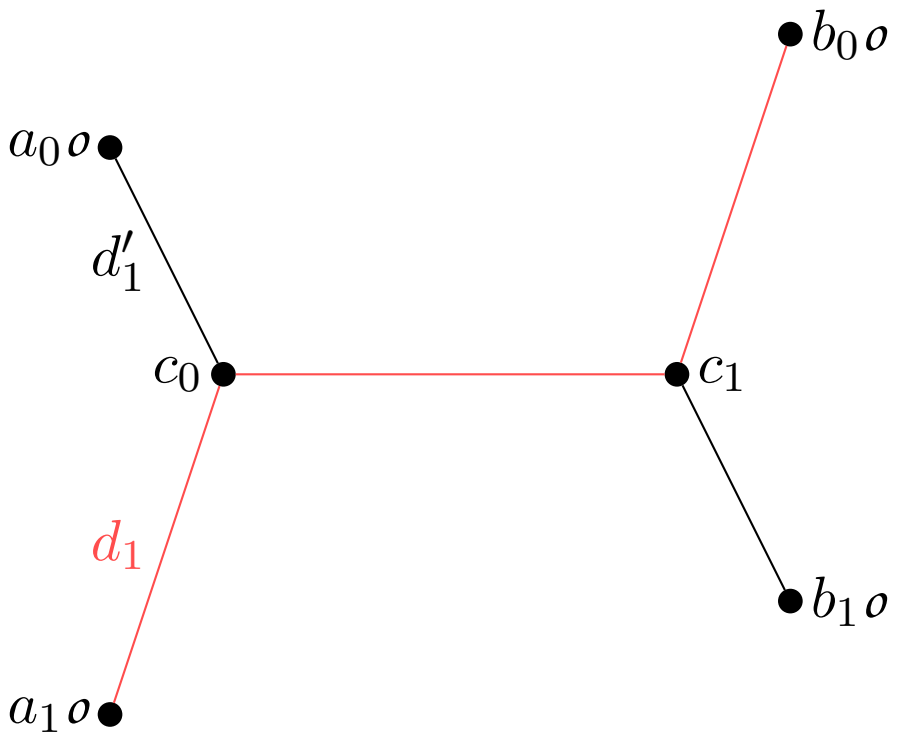
\begin{figure}[H]
\centering
\begin{tikzpicture}[scale=1.5]

\node[circle, draw, fill=black, inner sep=1.5pt] (A) at (-1,0) {};
\node[circle, draw, fill=black, inner sep=1.5pt] (B) at (1,0) {};

\node[circle, draw, fill=black, inner sep=1.5pt] (x) at (-1.5,-1.5) {};
\node[circle, draw, fill=black, inner sep=1.5pt] (y) at (-1.5, 1) {};

\node[circle, draw, fill=black, inner sep=1.5pt] (z) at (1.5, 1.5) {};
\node[circle, draw, fill=black, inner sep=1.5pt] (w) at (1.5,-1) {};

\draw [color=red!70] (A) -- (B);
\draw [color=red!70] (A) -- node[midway, left] {$d_1$} (x);
\draw (A) -- node[midway, left] {$d_1'$} (y);
\draw [color=red!70](B) -- (z);
\draw (B) -- (w);

\node[left]  at (A) {$c_0$};
\node[right]  at (B) {$c_1$};
\node[left]  at (x) {$a_1\mathscr{o}$};
\node[left] at (y) {$a_0\mathscr{o}$};
\node[right]  at (z) {$b_0\mathscr{o}$};
\node[right] at (w) {$b_1\mathscr{o}$}; 

\end{tikzpicture}
\caption{Case where $p(a_1 \mathscr{o})=p(a_0 \mathscr{o})$ and $d(a_1\mathscr{o}, p(a_0\mathscr{o}))> d(a_0 \mathscr{o},p(a_0\mathscr{o}))$}
\end{figure}

        $$ d(a_1\bp,b_0 \bp) = d(a_0,c_0) + d(c_0, b_0 \bp) >d(a_0 \bp, c_0) + d(c_0,b_0 \bp) = d^{\dagger}$$
           which is absurd. Therefore we have $d(a_0 \bp,c_0) = d(a_1 \bp,c_0)$. From this, we easily get that $mid[a_0 \bp,b_0 \bp] = mid[a_1 \bp,b_1 \bp]$ 
\end{proof}

\begin{corollary}\label{cor:configuration}
     Let $(a_0,b_0), (a_1,b_1) \in \EE \times \EE$ be such that $a_0^{-1}b_0 = b_1^{-1}a_1$ and $mid[a_0 \bp , b_0 \bp] \ne mid[a_1 \bp, b_1 \bp]$. Then, we are facing the following configuration : 
     \begin{itemize}
         \item $p(a_0 \bp) = p(b_1 \bp)$, 
         \item $p(a_1 \bp) = p(b_0 \bp)$,
         \item $mid[a_0 \bp,a_1\bp] = mid[b_0 \bp,b_1 \bp]$, 
         \item and $d(a_0 \bp, p(a_0 \bp)) \ne d(b_1 \bp, p(b_1 \bp))$.
     \end{itemize}
\end{corollary}

\begin{proof}
Suppose first that $p(a_0 \bp) = p(a_1 \bp)$. Then $p(b_0 \bp) = p(b_1 \bp)$ as well, and since $a_0^{-1}b_0 = b_1^{-1}a_1$ Proposition \ref{prop:upp} applies and gives $mid[a_0 \bp , b_0 \bp] = mid[a_1 \bp, b_1 \bp]$. This contradicts our hypothesis. Hence $p(a_0 \bp) = p(b_1 \bp)$ and $p(a_1 \bp) = p(b_0 \bp)$. 

In this case, Lemma \ref{lemma:midpoints} applies and gives $mid[a_0 \bp,a_1\bp] = mid[b_0 \bp,b_1 \bp]$. If moreover $d(a_0 \bp, p(a_0 \bp)) = d(b_1 \bp, p(b_1 \bp))$, then Proposition \ref{prop:upp} applies again and leads to the same contradiction.
\end{proof}

\subsection{Proof of the principal technical result}

\begin{definition}[Lexicographic gauge]
Let $\G:= \langle x_1,x_2,...,x_r \rangle$ a free group of rank $r$. Set $\mathcal{A}: = \{ x_i, x_{i}^{-1}, \quad 1 \le i \le n \}$. We consider the following order on the choosen basis : 

$$ \text{For all } 1 \le i \le r-1, \quad   x_i < x_i^{-1} <x_{i+1} < x_{i+1}^{-1} $$

 For every element in $\mathcal{A}$, we define its lexicographic gauge as follows

  $$\text{for all } \quad 1 \le i \le r, \text{ we set } i_{x_i} = 2i \text{ and } i_{x_i^{-1}}= 2i+1 $$

    Let $g \in \G$, then there exists a unique reduced decomposition of $g$ relative $\mathcal{A}$, i.e. : 

    $$ g = g_1 g_1\cdots g_k \text{ with } g_i\in \mathcal{A} \text{ such that } \forall g_i \ne g_{i+1}^{-1}$$

    $$ g \in \G \longmapsto \nu(g): = (i_{g_1},i_{g_2}, \cdots,i_{g_k}) \in (\N^{*})^k $$

    equipped with the lexicographical order. 
\end{definition}

\begin{definition}[Lexicographical antidistance]

For $X,Y \subset \G$, we define the lexicographical antidistance by : 

$$ \ddl(X,Y):= max_{\text{lexicographical order}}\{ (d(a\bp,b \bp),\nu(a^{-1}b)) \text{ with } (a,b) \in X \times Y \} $$

We also define, 

$$ \EEl(X,Y) := \{ (a,b) \in X \times Y : (a,b) \text{ realizes } \ddl(X,Y) \}$$

If a pair $(a,b) \in X \times Y $ we call $[a \bp, b \bp]$ a lexicographical antidiameter.

\end{definition}

\begin{lemma}\label{lemma:distancenull}
    Let $\zeta, \xi \in \KG$ with $\G$ a free group. Then, $\dd(\zeta, \xi) =0$ if and only if $\zeta \xi \in \K^{*}$
\end{lemma}

\begin{proof}
    If $\dd(\zeta, \xi) = 0$, then the cardinal of $\supp(\zeta)$ and $\supp(\xi)$ must be one, if not, we easily see that $\dd(\zeta, \xi) > 0$. 
\end{proof}

\begin{proposition}\label{proposition:technical}
    Let $\zeta, \xi \in \KG$. If $\begin{pmatrix} \zeta \\ \xi \end{pmatrix}$ is isotropic and $\dd (\zeta, \xi) > 0$ then there exists $E \in \ESp(2,\KG)$ such that 

        $$ \ddl (E \begin{pmatrix} \zeta \\ \xi \end{pmatrix}) < \ddl (\zeta, \xi).$$
    
\end{proposition}

\begin{proof}

Since $\begin{pmatrix} \zeta \\ \xi \end{pmatrix}$ is isotropic we have that elements of $\EE(\zeta, \xi)$ must vanishes in $\overline{\zeta} \xi - \overline{\xi}\zeta$. Thanks to extremal product property \ref{prop:extremalupp} if $(a_0,b_0) \in \EEl$ then it is realised only one in the product $\overline{\zeta} \xi$, which means that it vanishes with an element $b_1^{-1}a_1 \in \overline{\xi} \zeta$. \newline

Put $g: = a_0^{-1}b_0= b_1^{-1}a_1$  We define $\alpha(g) \in \K$ the coefficient of $a_0^{-1}b_0$ and $\beta(g) \in \K$ the coefficient of $b_1^{-1}a_1$  Finally, we have 

$$g:= a_0^{-1}b_0 = b_1^{-1 }a_1 \text{ and } \alpha (g)= \beta (g) \ne 0$$

Put $\zeta: = \lambda_{a_0}a_0+ \lambda_{a_1} a_1 + \sum_{a\ne a_0, a\ne a_1}\lambda_a a$ and $\xi = \mu_{b_0} b_0 + \mu_{b_1} b_1 + \sum_{b\ne b_0, b\ne b_1}\mu_b b$ then we have

$$\alpha (g) = \lambda_{a_0} \mu_{b_0} = \lambda_{a_1} \mu_{b_1} = \beta(g)$$

$$\text{Set }\tau := \frac{\mu_{b_0}}{\lambda_{a_1}} = \frac{\mu_{b_1}}{\lambda_{a_0}} $$

Therefore, we get 

$$ \tau \lambda_{a_0} = \frac{\mu_{b_1}}{\lambda_{a_0}} \times \lambda_{a_0} = \mu_{b_1} \text{ and } \tau \lambda_{a_1}=  \frac{\mu_{b_0}}{\lambda_{a_1}} \times \lambda_{a_1}= \mu_{b_0}$$

We denote by $d^{\dagger}: = \dd(\zeta, \xi)$.

\textbf{Case 1 : } $mid[a_0 \bp, b_0 \bp] = mid [a_1\bp,b_1 \bp]$ \newline
By Proposition \ref{prop:upp}, we have that $(a_0,b_0) = (b_1,a_1)$ 

In this case we consider 
$$\begin{pmatrix}
    1 & 0 \\
    -\tau & 1
\end{pmatrix} \begin{pmatrix}
    \zeta \\ \xi
\end{pmatrix}=\begin{pmatrix}
    \zeta \\ \xi - \tau\zeta
\end{pmatrix} $$

we have 

$$\xi -\tau \zeta = \mu_{b_0}b_0 +\mu_{b_1}b_1 +\sum_{b\ne b_0, b\ne b_1}\mu_b b+\frac{\mu_{b_1}}{\lambda_{a_0}}(\lambda_{a_0} a_0+ \lambda_{a_1} a_1) + \tau\sum_{a \ne a_0, a\ne a_1} \lambda_a a=  \sum_{b\ne b_0, b\ne b_1}\mu_b b+ \tau  \sum_{a \ne a_0, a\ne a_1}\lambda_a a  $$

Therefore, we have that 

$$\dd(\zeta,\xi-\tau \zeta) < \dd(\zeta,\xi) $$

\textbf{Case 2 : } $mid[a_0 \bp, b_0 \bp] \ne mid [a_1\bp,b_1 \bp]$ \newline

By corollary \ref{cor:configuration}, we are in the configuration 
\begin{itemize}
    \item $p(a_0 \bp) = p(b_1 \bp)$,
    \item $p(a_1 \bp) = p(b_0 \bp)$,
    \item $mid[a_0 \bp,a_1 \bp] = mid [b_0 \bp,b_1 \bp]$, 
    \item and $d(a_0 \bp, p(a_0 \bp)) \ne d(b_0 \bp, p(b_0 \bp))$.
\end{itemize}

We denote by $m:= mid[a_0 \bp,a_1 \bp] = mid [b_0 \bp,b_1 \bp] $. Without loss of generality, we suppose that  $d(a_0 \bp, p(a_0 \bp)) < d(b_0 \bp, p(b_0 \bp))$. \newline

We consider $$ \xi':= \xi- \tau b_1a_0^{-1}\zeta - \tau a_0b_1^{-1}\zeta$$

First, let us show that this operation actually deletes the elements that are responsible for obtaining the lexicographic diameter which are $b_0$ and $b_1$.

Remember that $a_0b_1^{-1} = b_0a_1^{-1}$ We have that 

$$\xi = \mu_{b_0} b_0 + \mu_{b_1}b_1 +\sum_{b \ne b_0, b \ne b_1} \mu_b b   $$

$$  (b_1a_0^{-1} \zeta + b_0a_1^{-1}\zeta) = \lambda_{a_0}b_1 + \lambda_{a_1} b_0 +\sum_{a \ne a_0}\lambda_a b_1a_0^{-1}a + \sum_{a \ne a_1}\lambda_a b_0a_1^{-1}a  $$

and since 

$$ \frac{\mu_{b_1}}{\lambda_{a_0}} \times \lambda_{a_0} = \mu_{b_1} \text{ and }  \frac{\mu_{b_1}}{\lambda_{a_0}} \times \lambda_{a_1}= \mu_{b_0}$$

We have $\xi' = \sum_{b \ne b_0, b \ne b_1} \mu_b b - \tau( \sum_{a \ne a_0}\lambda_a b_1a_0^{-1}a + \sum_{a \ne a_1}\lambda_a b_0a_1^{-1}a) $

In order to conclude, we need to estimate $\dd(\zeta, \xi')$ and since we have control over $\dd(\zeta, \xi)$ we need to estimate : 

$$\dd(\zeta, b_1a_0^{-1}\zeta) \text{ and }\dd(\zeta, a_0b_1^{-1}\zeta)$$

Also, note that for $g \in \G$ $D_g$ is an isometry with respect to $\dd$. Indeed, we have that $\dd(D_g\begin{pmatrix}
    \zeta \\ \xi
\end{pmatrix}) = \dd(g\zeta, g\xi) = \dd(\zeta, \xi)$. This means that translating by an element does not change the estimation we make on $\dd(\zeta, b_1a_0^{-1}\zeta) \text{ and }\dd(\zeta, a_0b_1^{-1}\zeta)$.

\textbf{Case 2.1 :} $m \in \G \bp$. \newline
In this case, there exists $h \in \G$ such that $m= h^{-1} \bp$. We have $D_h \in \Sp(2,\KG)$ and $D_h u \in \Nom$. 

  \begin{figure}[H]
\centering
\begin{tikzpicture}[scale=1.5]

\node[circle, draw, fill=black, inner sep=1.5pt] (A) at (-1,0) {};
\node[circle, draw, fill=black, inner sep=1.5pt] (B) at (1,0) {};

\node[circle, draw, fill=black, inner sep=1.5pt] (x) at (-2,-1.5) {};
\node[circle, draw, fill=black, inner sep=1.5pt] (y) at (-1.5, 1) {};

\node[circle, draw, fill=black, inner sep=1.5pt] (z) at (2, 1.5) {};
\node[circle, draw, fill=black, inner sep=1.5pt] (w) at (1.5,-1) {};

\node[circle, draw, fill=black, inner sep=1.5pt] (m) at (0,0) {};

\node[circle, draw, fill=black, inner sep=1.5pt] (a') at (-0.5,-1.3) {};

\node[circle, draw, fill=black, inner sep=1.5pt] (pa') at (-1.45,-0.7) {};

\node[circle, draw, fill=black, inner sep=1.5pt] (a'') at (-0.6,1.3) {};

\coordinate (pa'') at (-0.4,0) {};

\node[circle, draw, fill=black, inner sep=1.5pt] (a''') at (0.6,1.3) {};

\coordinate (pa''') at (0.4,0) {};

\draw  (A) -- (pa'');
\draw (pa''') -- (B) ;
\draw  (A) -- node[midway, left] {} (x);
\draw (A) -- node[midway, left] {} (y);
\draw (B) -- (z);
\draw (B) -- (w);

\draw  [dashed, color=red!70] (a''') -- node[midway, right] {$ \color{black} \arrowvert \color{red}a''\color{black} \arrowvert$} (pa''');

\draw  [dashed, color=red!70] (pa''') -- node[midway, right] {} (m);

\draw  (a') -- node[midway, right] {$\arrowvert a' \arrowvert$} (pa');

\draw [dashed] (a'') -- node[midway, right] { \color{black} $\arrowvert \color{red} a'' \color{black} \arrowvert$} (pa'');

\draw [dashed] (pa'') -- node[midway, right] {} (m);

\node[left]  at (A) {$c_0$};
\node[right]  at (B) {$c_1$};
\node[left]  at (x) {$b_1\mathscr{o}$};
\node[left] at (y) {$a_0\mathscr{o}$};
\node[right]  at (z) {$b_0\mathscr{o}$};
\node[right] at (w) {$a_1\mathscr{o}$};

\node[right] at (a') {$b_1a_0^{-1}a'\mathscr{o} $};

\node[right] at (a''') {$a''\mathscr{o} $};

\node[left] at (pa') {$b_1a_0^{-1}\mathscr{o} $};

\node[above] at (m) {$\mathscr{o}$}; 

\end{tikzpicture}
\caption{Case where $m \in \G \mathscr{o}$ }
\end{figure}

After translation, we have that 

$$ \arrowvert a_0 \arrowvert = \arrowvert a_1 \arrowvert \text{ and } \arrowvert b_0 \arrowvert = \arrowvert b_1 \arrowvert$$

Let $a',a'' \in \supp(\zeta)$, we have the following estimation using the triangular inequality: 

$$d(b_1a_0^{-1}a'\bp, a''\bp) \le d(b_1a_0^{-1}a'\bp,b_1a_0^{-1}\bp) + d(b_1a_0^{-1}\bp , \bp) + d(\bp, a'' \bp)$$

we know that $ d(b_1a_0^{-1} \bp,\bp) = \arrowvert b_1^{-1}a_0 \arrowvert \le \arrowvert \arrowvert b_1 \arrowvert -\arrowvert a_0 \arrowvert \arrowvert$, then 

$$ \quad \le \arrowvert a' \arrowvert + \arrowvert \arrowvert b_1 \arrowvert - \arrowvert a_0 \arrowvert \arrowvert+ \arrowvert a'' \arrowvert $$

 and since $\arrowvert b_1 \arrowvert > \arrowvert a_0 \arrowvert$ and by the diameters Lemma \ref{lemma:diameters}, we get that 

$$d(b_1a_0^{-1}a'\bp, a'' \bp ) \le \arrowvert a_0 \arrowvert + \arrowvert b_0 \arrowvert= d^{\dagger}$$

    \textbf{Case 2.2:} $ m\notin \G \bp$

In this case, there exists $h \in \G$ such that it minimizes the set $\{d(m,g^{-1}\bp), g \in [m,b_0 \bp] \}$.  We have $D_h \in \Sp(2,\KG)$ and $D_h u \in \Nom$. 

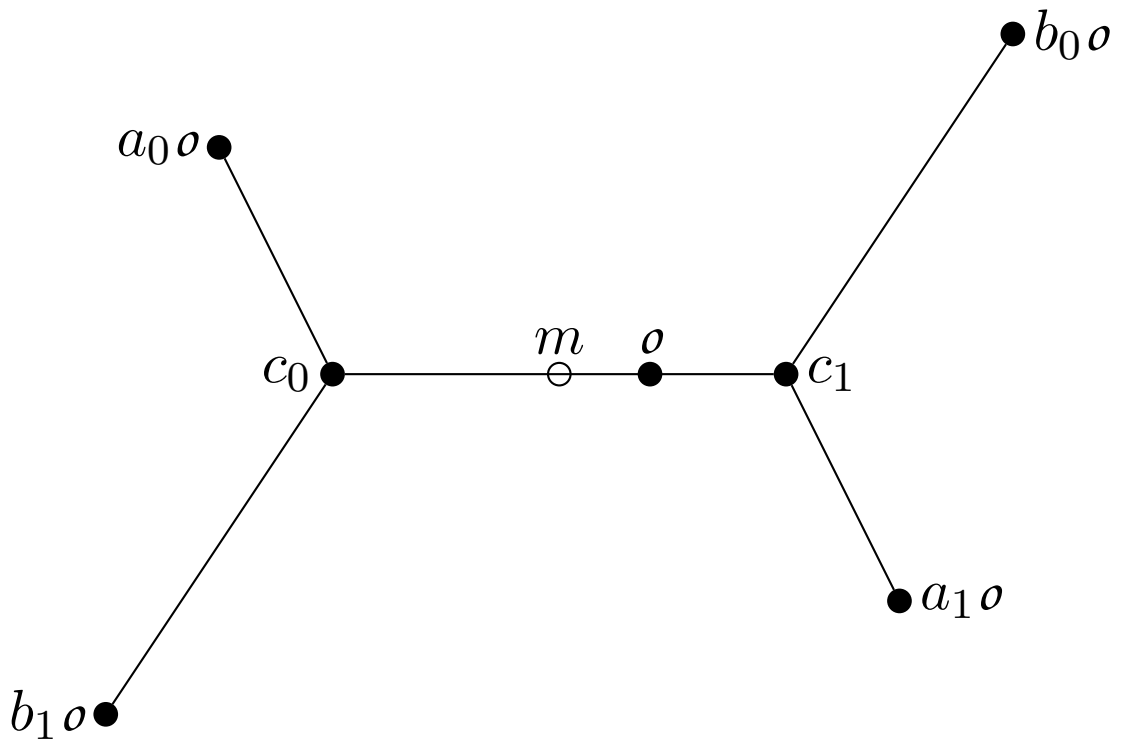
\begin{figure}[H]
\centering
\begin{tikzpicture}[scale=1.5]

\node[circle, draw, fill=black, inner sep=1.5pt] (A) at (-1,0) {};
\node[circle, draw, fill=black, inner sep=1.5pt] (B) at (1,0) {};

\node[circle, draw, fill=black, inner sep=1.5pt] (x) at (-2,-1.5) {};
\node[circle, draw, fill=black, inner sep=1.5pt] (y) at (-1.5, 1) {};

\node[circle, draw, fill=black, inner sep=1.5pt] (z) at (2, 1.5) {};
\node[circle, draw, fill=black, inner sep=1.5pt] (w) at (1.5,-1) {};

\node[circle, draw, fill=white, inner sep=1.5pt] (m) at (0,0) {};

\node[circle, draw, fill=black, inner sep=1.5pt] (m1) at (0.4,0) {};

\draw  (A) -- (B);
\draw  (A) -- node[midway, left] {} (x);
\draw (A) -- node[midway, left] {} (y);
\draw (B) -- (z);
\draw (B) -- (w);

\node[left]  at (A) {$c_0$};
\node[right]  at (B) {$c_1$};
\node[left]  at (x) {$b_1\mathscr{o}$};
\node[left] at (y) {$a_0\mathscr{o}$};
\node[right]  at (z) {$b_0\mathscr{o}$};
\node[right] at (w) {$a_1\mathscr{o}$};

\node[above] at (m) {$m$};

\node[above] at (m1) {$\mathscr{o}$};

\end{tikzpicture}
\caption{Case where $m \notin \G\mathscr{o}$}
\end{figure}

After translation, we have that 

$$ \arrowvert a_0 \arrowvert = \arrowvert a_1 \arrowvert +1 \text{ and } \arrowvert b_0 \arrowvert +1= \arrowvert b_1 \arrowvert$$

From the equality $a_0^{-1}b_0= b_1^{-1} a_1$ and the fact $\arrowvert a_0 \arrowvert < \arrowvert b_1 \arrowvert$, we deduce that there exists $k \in \G$ such that $b_1 = ka_0$. From this $b_1a_0^{-1} = k$ lies in the segment $[\bp, b_1 \bp]$. Also, we have that $(b_1a_0^{-1})^{-1}= k^{-1}$ and since $b_1a_0^{-1}= a_1b_0^{-1}$, we get that $k^{-1}= b_0a_1^{-1}$ and the same machinery implies that $a_0b_1^{-1}$ belongs to the segment $[\bp, b_0]$.

We get that

$$d(b_1a_0^{-1}a'\bp, a''\bp) \le d(b_1a_0^{-1}a'\bp,b_1a_0^{-1}\bp) + d(b_1a_0^{-1}\bp , \bp) + d(\bp, a'' \bp)$$

$$ = \arrowvert a' \arrowvert + \arrowvert \arrowvert b_1 \arrowvert - \arrowvert a_0\arrowvert \arrowvert + \arrowvert a'' \arrowvert$$

$$ = (\arrowvert a' \arrowvert + \arrowvert a' \arrowvert -\arrowvert a_0 \arrowvert) + \arrowvert b_1 \arrowvert$$

If $a'\bp$ and $a'' \bp$ project both on $[c_0,\bp[$ or $]\bp,c_1]$ then there must be a simplification in the geodesic $[b_1a_0^{-1}a'\bp,a''\bp]$ which means that its length is strictly less than $d^{\dagger}$. 

If the point $\bp$ belong to the geodesic between their projections than by the diameter Lemma \ref{lemma:diameters}, $\arrowvert a' \arrowvert+\arrowvert a'' \arrowvert \le \diam(\zeta)$ and we get that  $\arrowvert a' \arrowvert+\arrowvert a'' \arrowvert- \arrowvert a_0 \arrowvert \le \diam(\zeta)-\arrowvert a_0 \arrowvert = \arrowvert a_1 \arrowvert$. Our last computations gives that 

$$d(b_1a_0^{-1}a'\bp, a''\bp) \le \arrowvert a_1 \arrowvert + \arrowvert b_1 \arrowvert = d^{\dagger}$$

\textbf{ Equality case in the triangular inequality}
Equality holds in the triangular inequality if $\bp \in [b_1a_0^{-1}a' \bp, a'' \bp ]$ which forces $p(a'' \bp) \in [\bp, c_1]$ because $p(b_1a_0^{-1}a')\in  [c_0, \bp]$. We need this last lemma to conclude. 
    \begin{lemma}
        Let $a',a'' \in \supp(\zeta)$ such that $d(b_1 a_0^{-1}a' \bp, a'' \bp) = d^{\dagger} $. Then $[a' \bp,a'' \bp]$ is a diameter of $\supp(\zeta)$. Moreover, if $\nu ( (b_1a_0^{-1}a')^{-1} a''  )$ is maximal for the lexicographical   then $[a' \bp, a''\bp]$ is lexicographical diameter for $\supp(\zeta)$, i.e. $dist(a'\bp,a''\bp)= \diam(\zeta)$ and $\nu(a'^{-1})= \nu(a_0^{-1})$ and $\nu(a'')= \nu(a_1)$. 
    \end{lemma}

\begin{proof}[Proof of the Lemma]\label{lemma:lexicodiameter}
 In all cases, we must have $p(a'' \bp) \in [\bp,c_1]$ in order to have equality in the triangular inequality. Moreover, the word length of $(a''^{-1} b_1 a_0^{-1}a')$ and its inverse are the same which is $(a'^{-1}a_0b_1^{-1} a'')$ it correponds to the labelling of the path $[a'\bp , a_0b_1^{-1}a'' \bp] $ whose length is $d^{\dagger}$. The same analysis we did in Case 2.1 and Case 2.2 give us that $p(a' \bp ) \in [c_0, \bp]$. This exactly means that the word $a'^{-1}a''$ is reduced, and therefore $[a' \bp,a'' \bp]$ is a diameter of $\supp(\zeta)$. 

  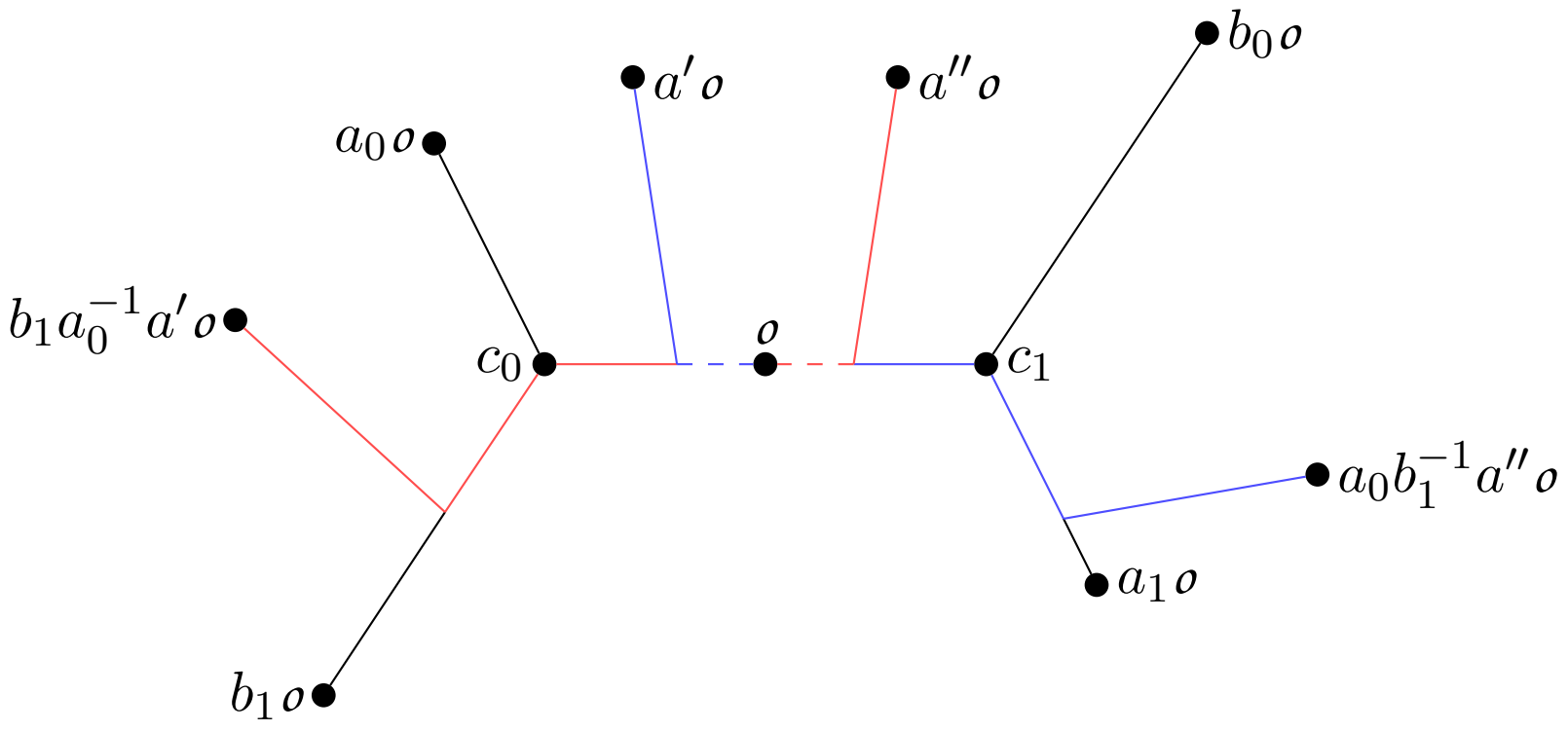
\begin{figure}[H]
\centering
\begin{tikzpicture}[scale=1.5]

\node[circle, draw, fill=black, inner sep=1.5pt] (A) at (-1,0) {};
\node[circle, draw, fill=black, inner sep=1.5pt] (B) at (1,0) {};

\node[circle, draw, fill=black, inner sep=1.5pt] (x) at (-2,-1.5) {};
\node[circle, draw, fill=black, inner sep=1.5pt] (y) at (-1.5, 1) {};

\node[circle, draw, fill=black, inner sep=1.5pt] (z) at (2, 1.5) {};
\node[circle, draw, fill=black, inner sep=1.5pt] (w) at (1.5,-1) {};

\node[circle, draw, fill=black, inner sep=1.5pt] (m) at (0,0) {};

\node[circle, draw, fill=black, inner sep=1.5pt] (a') at (-2.4,0.2) {};

\coordinate (pa') at (-1.45,-0.67) {};

\node[circle, draw, fill=black, inner sep=1.5pt] (a'') at (-0.6,1.3) {};

\coordinate (pa'') at (-0.4,0) {};

\node[circle, draw, fill=black, inner sep=1.5pt] (a''') at (0.6,1.3) {};

\coordinate (pa''') at (0.4,0) {};

\node[circle, draw, fill=black, inner sep=1.5pt] (ad) at (2.5,-0.5) {};

\coordinate (pa'''') at (1.35,-0.7) {};

\draw [color=red!70] (A) -- (pa'');
\draw [color=blue!70](pa''') -- (B) ;
\draw [color=red!70] (A) -- node[midway, left] {} (pa');
\draw  (pa') -- node[midway, left] {} (x);
\draw (A) -- node[midway, left] {} (y);
\draw  (B) -- (z);
\draw  [color=blue!70] (B) -- (pa'''');
\draw  (pa'''') -- (w);

\draw [color=blue!70] (pa'''') -- (ad);

\draw  [color=red!70] (a''') -- node[midway, right] {} (pa''');

\draw  [dashed, color=red!70] (pa''') -- node[midway, right] {} (m);

\draw  [color = red!70] (a') -- node[midway, right] {} (pa');

\draw [color = blue!70] (a'') -- node[midway, right] {} (pa'');

\draw [dashed, color = blue!70] (pa'') -- node[midway, right] {} (m);

\node[left]  at (A) {$c_0$};
\node[right]  at (B) {$c_1$};
\node[left]  at (x) {$b_1\mathscr{o}$};
\node[left] at (y) {$a_0\mathscr{o}$};
\node[right]  at (z) {$b_0\mathscr{o}$};
\node[right] at (w) {$a_1\mathscr{o}$}; 

\node[right] at (a'') {$a'\mathscr{o}$}; 

\node[right] at (ad) {$a_0b_1^{-1}a''\mathscr{o}$};

\node[left] at (a') {$b_1a_0^{-1}a'\mathscr{o} $};

\node[right] at (a''') {$a''\mathscr{o} $};

\node[above] at (m) {$\mathscr{o}$}; 

\end{tikzpicture}
\caption{Lexicographical diameter }
\end{figure}
We have that the paths $[a'\bp, a_0b_1a'' \bp]$ and $[b_1a_0^{-1}a'\bp, a''\bp]$ have the same labelling which both gives us the lexicographical gauge of the element $a'^{-1} a_0 b_1^{-1}a''$.

 By looking at the blue path, we see that in order for $\nu(a'^{-1} a_0 b_1^{-1}a'')$ to be maximal we must have  $\nu(a'^{-1})= \nu(a_0^{-1})$ which means that $a_0= a'$. Since $a'=a_0$, we get that $a'^{-1} a_0 b_1^{-1}a'' = b_1^{-1}a''$ and if it is maximal for the lexicographical gauge, we get that $\nu (a'') = \nu (a_1)$ which means that $a''= a_1$.
\end{proof}

From this Lemma, we see that extreme point with respect to $\ddl$ are obtained for $a' = a_0$ which leads to $b_1a_0^{-1}a'= b_1$. On the other hand, the same machinery can be applied verbatim, by "symmetry" to $a_0^{-1}b_1\zeta$, and we get that the extremal point with respect to $\ddl$ is obtained for $a'=a_1$ which lead to $a_0b_1^{-1}a_1$ which can be simplified using that $a_0b_1^{-1} = b_0a_1^{-1}$ to $b_0$.

To summarize, we showed that:
\begin{itemize}
    \item $\dd(\xi',\zeta) \le d^{\dagger}$. 
    \item The elements realizing lexicographical antidiameter $d^{\dagger}_{\ell}$ in $\xi'$ are $b_0$ and $b_1$ 
    \item and $b_0,b_1$ are no longer in the support of $\xi'$

\end{itemize}

Therefore, we get that 

$$\ddl(\xi',\zeta) < \ddl (\xi,\zeta)$$

\end{proof}

\begin{corollary}
    Let $\begin{pmatrix}
        \zeta \\ \xi 
    \end{pmatrix} \in \KG^{2}$. If the vector $\begin{pmatrix}\zeta \\ \xi \end{pmatrix}$ is isotropic, then the orbit of 
    $\begin{pmatrix}
        \zeta \\ \xi 
    \end{pmatrix} \in \KG^{2}$ 
    under the action of $\ESp(2,\KG)$ contains a vector of the form
    $\begin{pmatrix} \alpha \\ 0 \end{pmatrix}$ or 
    $\begin{pmatrix} 0 \\ \alpha \end{pmatrix}$ with $\alpha \in \KG$.
\end{corollary}

\begin{proof}
    \textbf{Case 1}: $\dd(\zeta, \xi) = -\infty$, i.e. $\zeta \times \xi= 0$. \newline Since $\KG$ is an integral domain, we have that $\zeta = 0$ or $\xi= 0$ so we have our statement.

    \textbf{Case 2}:  $\dd(\zeta, \xi) = 0 $. \newline
    By lemma \ref{lemma:distancenull}, we have that there exists $g \in \G$ and $\lambda, \mu \in \K^*$ such that $\zeta= \lambda g $ and $\xi= \mu g$. 
    Set $\tau:= \mu \lambda^{-1}$ we have that 

    $$\begin{pmatrix}
        1 & 0 \\
        -\tau & 1
    \end{pmatrix} \in \Sp(2,\K) \text{ and }\begin{pmatrix}
        1 & 0 \\
        -\tau & 1
    \end{pmatrix} \begin{pmatrix}
        \zeta \\ \xi
    \end{pmatrix}= \begin{pmatrix}
        \zeta \\ 0
    \end{pmatrix}$$

\textbf{Case 3}: $\dd(\zeta,\xi) > 0$. \newline 
By Proposition \ref{proposition:technical},  there exist $E \in \ESp(2,\KG)$  such that 

$$\ddl (A \begin{pmatrix} \zeta \\ \xi \end{pmatrix}) < \ddl(\zeta, \xi)$$

and by Lemma \ref{lemma:iso}, $AD_{h} \begin{pmatrix} \zeta \\ \xi \end{pmatrix} \in \Nom$. Since $\ddl$ is a well ordered set, iterating this process after finitely many steps until we get that $\dd(\zeta, \xi) \le 0$, which is dealt by Case 1 and Case 2.

\end{proof}

\subsection{Set of generators for \texorpdfstring{$\Sp(2,\KG)$}{Sp(2,KG)}}

\begin{theorem} \label{theorem:A}
     Let $\G$ be a finitely generated free group and $\K$ a field of characteristic different than 2. The group $\Sp(2,\KG)$ is generated by 

            $$\ESp(2,\KG) \text{, }  (D_{\lambda})_{\lambda \in \K^{*}} \text{ and }  (D_g)_{g \in \G} $$
    
\end{theorem}

\begin{proof}
   
    Let $S \in \Sp(2, \KG)$ and $\begin{pmatrix} \zeta \\ \xi \end{pmatrix} $ its first column which lies in $\Nom \cap \KG^{2,\times}$ since $S$ is symplectic. By Proposition \ref{proposition:technical}, there exists $E \in \ESp(2,\KG)$ such that $E \begin{pmatrix} \zeta \\ \xi \end{pmatrix}= \begin{pmatrix} \alpha \\ 0\end{pmatrix}$. Since $E$ is invertible and $\begin{pmatrix}
        \zeta \\ \xi
    \end{pmatrix}$ is unimodular, we have that $\alpha \in \KG^{\times}$.
   Since $E$ and $A$ belong to $\Sp(2,\KG)$, it follows by Proposition \ref{proposition:triangular} that 
    $$ EA = \begin{pmatrix}
        \alpha & \tau\\
        0 &\overline{\alpha}^1 \end{pmatrix} $$

    We have that 

    $$EAD_{\alpha^{-1}} =\begin{pmatrix}
        \alpha & \tau\\
        0 &\overline{\alpha}^1 \end{pmatrix} \begin{pmatrix}
        \alpha^{-1} & 0\\
        0 &\overline{\alpha} \end{pmatrix}= \begin{pmatrix}
        1 & \tau \overline{\alpha}\\
        0 & 1 \end{pmatrix} \in \ESp(2,\KG) $$

        therefore $A = E'D_{\alpha}$
    with $E' \in \ESp(2,\KG)$ 
\end{proof}

\bibliographystyle{plain}
			\bibliography{Bib.bib}	

\sc{ \small Adem Zeghib, 
Institut Fourier, Laboratoire de mathématique, Université Grenoble Alpes, Grenoble, France.\\
Email address: adem.zeghib (at) univ-grenoble-alpes.fr} 

\end{document}